\documentclass[final,3p,nopreprintline]{elsarticle}
\usepackage[T1]{fontenc}
\usepackage{lmodern,amsmath,amssymb,amsthm}
\usepackage[hidelinks]{hyperref}
\hypersetup{pdftitle={The logarithmic free spectrum of a finite group},
  pdfauthor={},pdfsubject={Kourovka Notebook Problem 21.102}}
\journal{Journal of Algebra}
\newtheorem{theorem}{Theorem}[section]
\newtheorem{lemma}[theorem]{Lemma}
\newtheorem{proposition}[theorem]{Proposition}
\theoremstyle{remark}
\newtheorem{example}[theorem]{Example}
\newcommand{\Var}{\operatorname{var}}
\newcommand{\Q}{\mathbb Q}
\newcommand{\R}{\mathbb R}
\newcommand{\F}{\mathbb F}
\newcommand{\ordp}{\nu_p}

\begin{document}
\begin{frontmatter}
\title{The logarithmic free spectrum of a finite group}

\author[1]{Guangqi Xue}
\ead{xueguangqi2003@163.com}
\author[1]{Jiang Yang}
\ead{yangjiangdy@126.com}
\author[1]{Rongyan Yao\corref{cor1}}
\ead{yaorongyan888@163.com}
\cortext[cor1]{Corresponding author}
\address[1]{School of Mathematical Sciences, Guangxi Minzu University,
Nanning 530006, Guangxi, China}

\begin{abstract}
Let \(f_G(n)\) be the order of the relatively free group of rank \(n\) in
the variety generated by a finite group \(G\). We prove that
\((\log f_G(n))^{1/n}\) converges to an integer, answering Problem
21.102 of the \emph{Kourovka Notebook}. For nontrivial \(G\), the ratio
\(\log f_G(n+1)/\log f_G(n)\) has the same limit. More precisely, for
each prime \(p\) dividing \(|G|\), the generating function of the
\(p\)-adic valuations of \(f_G(n)\) is rational, with poles among the
reciprocals of the integers from \(1\) to \(|G|\). The proof factors the
order of the group of word maps into successive evaluation indices.
Ordered identifications of variables give a finite automaton for
each prime-power divisibility condition on these indices.
\end{abstract}
\end{frontmatter}
\thispagestyle{plain}

\section{Introduction}\label{sec:intro}

Let \(F_G(n)\) denote the free group of rank \(n\) in the variety
\(\Var(G)\) generated by a finite group \(G\). Its order \(f_G(n)\), as
a function of \(n\), is the \emph{free spectrum} of \(G\). Already
for an abelian group of exponent \(e\) one has \(f_G(n)=e^n\).
At the other extreme, the logarithm of \(f_G(n)\) can grow
exponentially in \(n\). Put \(a_n(G)=\log f_G(n)\) and \(q=|G|\),
using the natural logarithm. Representing the elements of \(F_G(n)\)
by word maps on \(G^n\) gives \(f_G(n)\le q^{q^n}\). In particular,
the upper limit of \(a_n(G)^{1/n}\) is at most \(q\).

For finite nilpotent \(G\), Higman's results on relatively free
groups give a polynomial upper bound on \(a_n(G)\) \cite{HigmanOrders}.
For locally finite varieties in general, Ol'shanskii constructed
continuum many varieties with distinct free spectra \cite{Ol1973}.
For the variety generated by \(A_5\), Cocke and Skabelund obtained
an exact formula \cite{Cocke}. Olshanskii's recent preprint
\cite[Theorem~1]{Ol2026} shows that a nontrivial finite group attains
the upper bound \(q\) precisely when it has a unique minimal
nontrivial normal subgroup and that subgroup is nonabelian.

In Problem~21.102 of the \emph{Kourovka Notebook}
\cite[21st ed., p.~194]{KN}, Olshanskii asks whether the full sequence
\(a_n(G)^{1/n}\) converges to an integer for every finite group \(G\).
The upper limit, its possible values, and the ratios of successive
logarithms are addressed separately in \cite[\S5, Questions~1--3]{Ol2026}.

\begin{theorem}\label{th:root}
If \(G\ne 1\), then \(\lim_{n\to\infty}a_n(G)^{1/n}=d(G)\) for some
integer \(1\le d(G)\le |G|\). For the trivial group the limit is \(0\).
\end{theorem}

\begin{theorem}\label{th:rational}
Let \(G\) be a finite group of order \(q\). For every prime \(p\mid q\),
the valuation series \(V_{G,p}(t)=\sum_{n\ge1}\ordp(f_G(n))t^n\)
is a rational function over \(\Q\) whose denominator is a product of
factors \(1-jt\), \(1\le j\le q\), with repetitions allowed.
There are polynomials \(P_1,\ldots,P_q\in\R[X]\) such that, for all
sufficiently large \(n\),
\begin{equation}\label{eq:exact}
                    a_n(G)=\sum_{j=1}^{q}P_j(n)j^n .
\end{equation}
If \(G\ne 1\), there are \(C>0\) and an integer \(s\ge0\) with
\[
     a_n(G)\sim C n^s d(G)^n,\qquad
     \lim_{n\to\infty}\frac{a_{n+1}(G)}{a_n(G)}=d(G).
\]
\end{theorem}

The first proof of Theorem~\ref{th:root} allows constants in word maps.
This makes deletion of any input coordinate possible, and the theorem
then follows from a result on subsequence-closed languages. To obtain
\eqref{eq:exact}, we keep the original rank and work with ordinary
group words. The local information we need is a subgroup of \(G\)
obtained by fixing earlier evaluations of a word map. Its behavior
under ordered identifications of variables is the group instance of
the fork monotonicity in \cite[Lemma~5.2]{AMM} and
\cite[Lemma~4.3]{AM}. The order on words is also the one used by Sam
and Snowden \cite[\S8.2]{SS}. We give the counting argument for these
particular subgroups, since it determines which integer in
Theorem~\ref{th:root} occurs.

\section{Preliminaries}\label{sec:prelim}

This section realizes the relatively free group as a group of word
maps and expresses its order in terms of successive evaluations.
We also fix the two notions of order on words used below.

A variety of groups is a class defined by group identities.
The variety \(\Var(G)\) is defined by all identities valid in \(G\).
The group \(F_G(n)\) is free on \(n\) generators for homomorphisms
into groups in this variety. We use the usual group signature with
multiplication, inversion and the identity constant
\cite[Ch.~1]{Neumann}. Let \(W_n\le G^{G^n}\) be the subgroup,
under pointwise multiplication, generated by the coordinate
projections. Its elements are the \(n\)-variable word maps on \(G\).
The homomorphism from the abstract free group on \(n\) letters onto
\(W_n\) has as kernel exactly the words \(w\) for which \(w=1\)
is an identity of \(G\). Hence \(W_n\simeq F_G(n)\).

Fix a total order on the underlying set of \(G\), and use the
lexicographic order on tuples of each fixed length. If
\(B\le G^{G^n}\) and \(u\in G^n\), define
\begin{align*}
 K_{<u}(B)&=\{w\in B:w(x)=1\text{ for every }x<u\},\\
 H_B(u)&=\{w(u): w\in K_{<u}(B)\}\le G .
\end{align*}
Evaluation at \(u\) is a homomorphism on \(K_{<u}(B)\). Its kernel
is \(K_{\le u}(B)\), defined by also requiring \(w(u)=1\).
Listing the tuples of \(G^n\) in increasing order gives a chain from
\(B\) to the identity subgroup in which the successive indices are
the orders \(|H_B(u)|\). Thus
\begin{equation}\label{eq:product}
              |B|=\prod_{u\in G^n}|H_B(u)|.
\end{equation}
This formula does not require the evaluations at different tuples to
be independent. For \(B=W_n\) we abbreviate \(H_B(u)\) to \(H(u)\).
For a positive integer \(m\), \(\ordp(m)\) denotes the exponent of
the prime \(p\) in \(m\), with \(\ordp(1)=0\).

For a finite alphabet \(A\), let \(A^*\) denote the finite words on
\(A\), including the empty word. Write \(u\preceq v\) if \(u\) is
obtained from \(v\) by deleting positions while preserving the order
of the others. A language is a subset of \(A^*\).
A quasi-order is a \emph{well-quasi-order} if every infinite sequence
contains an earlier term below a later one. Higman's lemma
\cite{HigmanOrder} gives this property for \((A^*,\preceq)\).
We use lexicographic order for the kernels in \eqref{eq:product} and
subsequence order to compare words of different lengths.

\section{The growth of the free spectrum}\label{sec:main}

\subsection{A direct proof of the root limit}

\begin{proof}[Proof of Theorem~\ref{th:root}]
Assume \(q>1\). Adjoin the constant maps with values in \(G\) to the
generators of \(W_n\), and denote the resulting subgroup of \(G^{G^n}\)
by \(U_n\). Set \(b_n=|U_n|\). Specializing the last \(q\) variables
to a fixed enumeration of \(G\) maps \(W_{n+q}\) onto \(U_n\), since
the first \(n\) projections give the ordinary variables and the last
\(q\) give all constants. In particular,
\begin{equation}\label{eq:sandwich}
                         f_G(n)\le b_n\le f_G(n+q).
\end{equation}

Let \(\mathcal D\) consist of the empty word and those tuples \(u\)
for which \(H_{U_{|u|}}(u)\ne1\). Suppose a nonempty word \(v\) is
obtained by deleting letters from \(u\). Inserting the deleted letters
as fixed constants defines a lexicographic order embedding
\(\iota:G^{|v|}\to G^{|u|}\) with \(\iota(v)=u\). If \(w\in U_{|u|}\)
is trivial before \(u\) and nontrivial at \(u\), then \(w\circ\iota\)
is a word map with constants that is trivial before \(v\) and
nontrivial at \(v\). Thus \(\mathcal D\) is closed under subsequences.
It contains a word of each positive length, since all constants are
available at the least tuple.

Write \(c_n=|\mathcal D\cap G^n|\). Each nontrivial factor in
\eqref{eq:product} has order between \(2\) and \(q\), so
\[
                     c_n\log 2\ \le\ \log b_n\ \le\ c_n\log q .
\]
By the theorem on subsequence-closed languages proved by Albert in
\cite[Proposition~7.4]{Vatter}, \(c_n^{1/n}\) tends to an integer
\(d\). Since \(1\le c_n\le q^n\), we have \(1\le d\le q\), and
\((\log b_n)^{1/n}\to d\). For \(n>q\), \eqref{eq:sandwich}
gives \(b_{n-q}\le f_G(n)\le b_n\). The lower bound has the same
root limit because
\[
    (\log b_{n-q})^{1/n}
    =\big((\log b_{n-q})^{1/(n-q)}\big)^{(n-q)/n}\longrightarrow d .
\]
This proves the assertion. If \(q=1\), then \(f_G(n)=1\) for every
\(n\), and the asserted root limit is zero.
\end{proof}

\subsection{Ordered variable identifications}

We now recover the exact orders of the ordinary word-map groups as
products indexed by languages. For \(p\mid q\) and
\(1\le h\le \ordp(q)\), set
\[
   \mathcal L_{p,h}=\{u\in G^*: |u|>0,\ p^h\mid |H(u)|\}.
\]
By Lagrange's theorem \(|H(u)|\) divides \(q\).
Taking valuations in \eqref{eq:product} and counting each exponent
one level at a time gives, at every rank \(n\ge1\),
\begin{equation}\label{eq:levels}
  \ordp(f_G(n))=
       \sum_{h=1}^{\ordp(q)}|\mathcal L_{p,h}\cap G^n|.
\end{equation}

Write \([n]=\{1,\ldots,n\}\). A surjection \(\pi:[m]\to[n]\) is
\emph{ordered} if \(\min\pi^{-1}(1)<\cdots<\min\pi^{-1}(n)\).
It sends \(x\in G^n\) to \(\pi^*x=(x_{\pi(1)},\ldots,x_{\pi(m)})\).

\begin{lemma}\label{lem:ordered}
For each ordered surjection \(\pi:[m]\to[n]\) and each \(u\in G^n\),
\(H(\pi^*u)\le H(u)\).
\end{lemma}
\begin{proof}
If \(x<u\) first differs from \(u\) at place \(i\), then all positions
before \(\min\pi^{-1}(i)\) have indices smaller than \(i\) under
\(\pi\). At \(\min\pi^{-1}(i)\) the entries are \(x_i<u_i\).
Hence \(\pi^*x<\pi^*u\). For a word map \(w\in W_m\) that is trivial
before \(\pi^*u\), substitution of variables gives \(w\circ\pi^*\in W_n\),
trivial before \(u\), with value \(w(\pi^*u)\) at \(u\).
This realizes every element of \(H(\pi^*u)\) in \(H(u)\).
\end{proof}

Fix a list \(b_1,\ldots,b_r\) of distinct elements of \(G\), and put
\(B_i=\{b_1,\ldots,b_i\}\). Words with this list of first occurrences
have a unique decomposition
\begin{equation}\label{eq:blocks}
         b_1u_1 b_2u_2\cdots b_ru_r,\qquad u_i\in B_i^* .
\end{equation}

\begin{lemma}\label{lem:down}
For a fixed list of first occurrences, the block tuples
\((u_1,\ldots,u_r)\) whose words belong to \(\mathcal L_{p,h}\)
form a downward-closed set under coordinatewise subsequence order.
Its complement is the upward closure of finitely many block tuples.
\end{lemma}
\begin{proof}
Suppose \(u_i\preceq v_i\) for all \(i\), and denote the two words of
the form \eqref{eq:blocks} by \(u\) and \(v\). Match the displayed
\(b_i\)'s and a subsequence embedding in each block, in order.
Map matched positions in \(v\) to their partners in \(u\).
For an unmatched position of \(v_i\), send it to the displayed first
occurrence of its letter in \(u\). This first occurrence is among
\(b_1,\ldots,b_i\), so its matching position in \(v\) has already been
read. Hence the first preimage of each position of \(u\) is its matched
position. The resulting surjection \(\pi\) is ordered and \(v=\pi^*u\).
Lemma~\ref{lem:ordered} and Lagrange's theorem give
\(|H(v)|\mid |H(u)|\), proving downward closure.

Tag the letters of block \(i\) with \(i\) and concatenate the tagged
blocks. Subsequence comparison of these words is exactly componentwise
comparison of the blocks, even when some are empty. Higman's lemma
applies to this finite tagged alphabet. An upward-closed subset
therefore has a finite generating set. Otherwise one could
successively choose an element outside the upward closures of all
previous choices, contradicting the well-quasi-order property.
\end{proof}

\subsection{Counting by a triangular transition matrix}

A deterministic finite automaton in this proof has one initial state
and designated accepting states. Each state admits at most one
transition for each input letter. A missing transition rejects the
word. We give the construction because the diagonal entries of its
transition matrix control the spectrum.

\begin{proposition}\label{prop:automata}
For fixed \(p,h\), the language \(\mathcal L_{p,h}\) is a finite
disjoint union of languages of deterministic finite automata whose
only directed cycles are self-loops.
\end{proposition}
\begin{proof}
Use one automaton for each possible list \(b_1,\ldots,b_r\).
By Lemma~\ref{lem:down}, membership in this part of \(\mathcal L_{p,h}\)
means avoiding a finite set \(\mathcal T\) of forbidden block tuples.
A tuple \((t_1,\ldots,t_r)\in\mathcal T\) forbids the word exactly
when \(t_i\preceq u_i\) for every \(i\).

The state stores the current block \(i\) and, for each forbidden tuple
and each block, the length of the longest prefix of \(t_i\) already
seen as a subsequence in that block. All counters start at zero.
An ordinary letter of \(B_i\) increments an incomplete counter in
block \(i\) precisely when it equals the next required letter.
Appending one letter can extend a matched prefix by at most one,
so this update gives the correct lengths. At stage \(i<r\) the
letter \(b_{i+1}\) starts the next block and is consumed as its
distinguished first occurrence. Counters from the preceding block
are frozen. Initially only \(b_1\) is permitted. Any unexpected new
letter is rejected, as is any letter outside \(B_r\) at the last stage.

Accept at stage \(r\) if every forbidden tuple has at least one
incomplete component. A target of length zero is complete from the
start. An empty forbidden set imposes no condition. There are only
finitely many bounded counters and stages. Every transition between
distinct states increases the stage or a counter, and none of these
quantities decreases. This excludes cycles through distinct states.
The finitely many lists of first occurrences partition the nonempty
words, giving the disjointness assertion.
\end{proof}

\begin{proof}[Proof of Theorem~\ref{th:rational}]
Consider an automaton of Proposition~\ref{prop:automata} with nonempty
language. Keep only states on a path from the initial state to an
accepting state. After erasing self-loops the graph is acyclic, so
number the remaining states in a topological order. Let \(M_{ij}\)
count the letters sending state \(i\) to state \(j\). The matrix
\(M\) is upper triangular, and \(M_{ii}\) is a number in
\(\{0,1,\ldots,q\}\). If \(e\) is the row vector of the initial state
and \(b\) the column indicator of accepting states, determinism gives
\(eM^n b\) accepted words of length \(n\). Consequently its ordinary
generating function is
\begin{equation}\label{eq:matrix}
  \sum_{n\ge0}eM^n b\,t^n=e(I-tM)^{-1}b,\qquad
  \det(I-tM)=\prod_i(1-M_{ii}t).
\end{equation}
The first identity is the matrix geometric series over \(\Q[[t]]\).
The adjugate formula then gives the claimed possible denominator
factors. An empty language contributes the zero series, and a zero
diagonal entry contributes the factor \(1\). Summing first over the
disjoint languages and then over \(h\) in \eqref{eq:levels} proves
the assertion about \(V_{G,p}\).

All prime divisors of \(f_G(n)\) divide \(q\) by \eqref{eq:product}.
Thus
\[
             \sum_{n\ge1} a_n(G)t^n
                    =\sum_{p\mid q}(\log p)\,V_{G,p}(t).
\]
In this and subsequent sums indexed by \(p\), only primes are included.
Expansion in partial fractions gives \eqref{eq:exact}, since a term \((1-jt)^{-k}\)
has coefficient \(\binom{n+k-1}{k-1}j^n\) at \(t^n\), and a polynomial
part affects only finitely many ranks. For \(G=1\) the left side is zero.
For \(G\ne1\) the first projection is a nonidentity word map at every
positive rank. Thus \(a_n(G)\ge\log 2\), and some \(P_j\) is nonzero.
Let \(d\) be the largest such \(j\), let \(s=\deg P_d\), and let \(C\)
be its leading coefficient. Dividing \eqref{eq:exact} by \(n^sd^n\)
gives the limit \(C\), since every term of smaller base tends to zero
after division. Eventual positivity gives \(C>0\).
Taking \(n\)-th roots identifies \(d=d(G)\), and division of the
asymptotics at \(n+1\) and \(n\) gives the ratio limit. For \(G=1\)
the ratio is undefined.
\end{proof}

The integer \(d(G)\) also has a description in the automata just used.
For \(G\ne1\), let \(D\) be the largest number of loop letters at
any retained state, over all \(p,h\) and all lists. If \(D=0\), all
the retained graphs are acyclic and accept only finitely many words,
contrary to \(a_n(G)>0\) at every rank. Formula~\eqref{eq:matrix}
gives \(d(G)\le D\). At a state with \(D\) loop letters, fix a path
from the initial state and a path to acceptance, with combined length
\(\ell\). Inserting freely chosen loop letters gives \(D^{n-\ell}\)
distinct accepted words at length \(n\ge\ell\). This contribution to
\(a_n(G)\) has positive weight \(\log p\). Taking roots gives
\(d(G)\ge D\).

\subsection{Two examples}

\begin{example}
For a nontrivial finite abelian group of exponent \(e\), a word map is
given by its \(n\) exponent sums modulo \(e\). If a word is an identity,
setting all but one variable equal to the identity shows that its
exponent sum in the remaining variable is divisible by \(e\).
Every choice of sums occurs. Hence \(f_G(n)=e^n\) and \(d(G)=1\).
\end{example}

\begin{example}
The group \(S_3\) has \(d(S_3)=2\). Write it as
\(\F_3\rtimes\{1,-1\}\), with product \((a,e)(b,f)=(a+eb,ef)\).
For fixed signs \((e_1,\ldots,e_n)\), the translation part of a word
is a linear form over \(\F_3\) in the \(n\) translation variables.
This follows by multiplication and inversion of affine maps. Its sign
is determined by the exponent sums modulo \(2\). Thus there are at
most \(2^n3^{n2^n}\) word maps.

For a lower bound write \(m=n-1\) and evaluate \(m\) variables at
\((0,e_i)\) and the last variable \(y\) at \((1,1)\). For each
\(S\subseteq[m]\), set \(u_S=\prod_{i\in S}x_i\) in increasing
order. The word \(u_Syu_S^{-1}\) is then translation by
\(\chi_S(e)=\prod_{i\in S}e_i\). These functions are linearly
independent over \(\F_3\), since summing \(\chi_S\chi_T\) over all sign
vectors gives zero when \(S\ne T\) and \(2^m\ne0\) in \(\F_3\)
when \(S=T\). Products of the conjugates, in a fixed order with
exponents \(0,1,2\), therefore give at least \(3^{2^m}\) distinct
word maps. Thus
\[
  2^{n-1}\log3\ \le\ a_n(S_3)\ \le\ n\log2+n2^n\log3 .
\]
Both bounds have \(n\)-th root tending to \(2\).
\end{example}

\section*{Declaration of generative AI and AI-assisted technologies in the manuscript preparation process}
OpenAI's ChatGPT (GPT-6) was used to assist with checking and refining
the mathematical arguments, comparing references, and drafting and
revising the exposition. The authors take responsibility for the
proofs, references, and final manuscript.

\end{document}